\documentclass[12pt,reqno]{amsart}
\usepackage{amsmath}
\usepackage{amssymb}
\usepackage{amstext}
\usepackage{mathrsfs}
\usepackage{a4wide}
\usepackage{graphicx}
\usepackage{bm}
\allowdisplaybreaks \numberwithin{equation}{section}
\usepackage{color}
\usepackage{cases}
\usepackage{amsthm}

\usepackage{hyperref}
\hypersetup{hypertex=true,
            colorlinks=true,
            linkcolor=blue,
            anchorcolor=blue,
            citecolor=blue }

\numberwithin{equation}{section}
\theoremstyle{plain}

\newtheorem{theorem}{Theorem}[section]
\newtheorem*{thmm}{Theorem A}
\newtheorem*{thmmm}{Theorem B}

\newtheorem{proposition}[theorem]{Proposition}
\newtheorem{corollary}[theorem]{Corollary}
\newtheorem{lemma}[theorem]{Lemma}

\newtheorem{definition}[theorem]{Definition}

\theoremstyle{remark}
\newtheorem{remark}[theorem]{Remark}

\def\d{\mathrm{d}}

\newcommand{\R}{\mathbb{R}}

\newcommand{\LL}{\mathcal{L}}

\newcommand{\s}{\mathcal{S}(\R^N)}

\begin{document}

\title[symmetry of nonnegative solutions]{Symmetry of nonnegative weak solutions to a class of quasilinear elliptic equations}%[页眉短标题]{文章题目}

 \author{Weicheng Zhan}

\address{Weicheng Zhan, School of Mathematical Sciences, Xiamen University, Xiamen 361005, P.R. China}
\email{zhanweicheng@amss.ac.cn}

\begin{abstract}
In this paper, we study the symmetry properties of nonnegative solutions to the following quasilinear elliptic problem:
\[
\begin{cases}
- \operatorname{div}\!\bigl(A(|\nabla u|)\nabla u\bigr) = f(u)
& \text{in } B_R, \\
u = 0
& \text{on } \partial B_R.
\end{cases}
\]
Under mild assumptions on \( A \) and \( f \), we prove that any nonnegative weak solution \( u \) must be radially symmetric.
This result provides an affirmative answer to a conjecture proposed by P.-L. Lions in \cite{LionsMR653200} (Applicable Anal., 12 (1981), pp. 267--272). Moreover, analogous symmetry results are obtained for annular domains. In addition, we establish an extension of the Gidas–Ni–Nirenberg theorem to $p$-Laplace equations. The proof is based on a novel combination of the method of continuous Steiner symmetrization and the strong maximum principle.

\bigskip
\noindent\textbf{Keywords}: Radial symmetry, Quasilinear equations, Degenerate elliptic operators, Borel measurable nonlinearities

\bigskip

\noindent \textbf{Mathematics Subject Classification (2020)}: 35J60, 35B06, 35B50, 35J92
\end{abstract}

\maketitle

\tableofcontents

\bibliographystyle{siam}

\section{Introduction and Main results}
In their seminal work \cite{GidasMR544879}, Gidas, Ni and Nirenberg established the symmetry of positive solutions to certain uniformly elliptic equations posed in symmetric domains. A representative result is the following.
\begin{thmm}[\cite{GidasMR544879}]
Let \( N \ge 1 \) and \( R>0 \). We denote by \( B_R \subset \mathbb{R}^N \) the open ball of radius \( R \) centered at the origin. Suppose that \( f:[0,\infty)\to \mathbb{R} \) admits a decomposition
\begin{equation}\label{0-0}
  f = f_1 + f_2,
\end{equation}
where \( f_1 \) is locally Lipschitz continuous and \( f_2 \) is nondecreasing.
Let \( u \in C^2(\overline{B_R}) \) be a positive solution of
\begin{equation}\label{1-1}
  \begin{cases}
-\Delta u = f(u) & \text{in } B_R, \\
u = 0 & \text{on } \partial B_R.
\end{cases}
\end{equation}
Then \( u \) is radially symmetric and strictly decreasing. More precisely, there exists a function \( U \in C^2([0,R]) \) such that
\[
u(x) = U(|x|) \quad \text{for all } x \in B_R,
\]
and
\[
U'(r) < 0 \quad \text{for all } r \in (0,R).
\]
\end{thmm}

We point out that, although in Theorem A the function $f_2$ is assumed to be merely nondecreasing—and hence may \emph{a priori} admit jump discontinuities—the $C^2$ regularity of $u$ prevents such discontinuities from playing any effective role.

By contrast, in the framework of weak solutions the nonlinearity $f$ may indeed be discontinuous. This situation was analyzed by Fraenkel \cite[Theorem 3.6]{FraenkelMR1751289}, where, in addition, $f_2$ is required to vanish identically on $[0,\kappa]$ for some $\kappa>0$. This additional condition is mainly imposed to ensure that the moving plane procedure can be initiated. Radial symmetry of nonnegative weak solutions to \eqref{1-1} is also known in the case where $f$ is nonincreasing; see, e.g., Burton--McLeod \cite{BurtonMR1135975}. In all these results, although $f$ is allowed to be discontinuous, any discontinuities are necessarily of jump type.

This naturally leads to the question of how little regularity on $f$ suffices to guarantee symmetry of nonnegative weak solutions to \eqref{1-1}. Somewhat surprisingly, P.-L. Lions \cite{LionsMR653200} established radial symmetry in dimension \( N = 2 \) under the sole assumption that \( f \) is a positive, locally bounded measurable function. This shows that extremely weak regularity suffices, provided that \( f \) does not change sign. On the other hand, for certain sign-changing nonlinearities \( f \), positive solutions of \eqref{1-1} may fail to be radially symmetric even when \( f \) is H\"older continuous; see \cite{Bro2022MR4375744} for an example. It is also worth noting that Lions conjectured in \cite{LionsMR653200} that analogous symmetry results should hold in higher dimensions.

Recently, Serra \cite{SerraMR3003296} extended the result of Lions to dimensions \( N \ge 3 \), under additional growth assumptions on \( f \), and also treated the case of the \( p \)-Laplacian. More precisely, he proved the following.

\begin{thmmm}[\cite{SerraMR3003296}]
Let \( N \ge 2 \), $R>0$, and \( 1 < p < \infty \). Suppose that \( f : [0,\infty) \to \mathbb{R} \) is a nonnegative, locally bounded Borel measurable function. Let $0\not \equiv u \in C^{1}(B_R) \cap C(\overline{B_R})$ be a nonnegative weak solution of
\begin{equation}\label{1-2}
\begin{cases}
-\Delta_p u := -\operatorname{div}\left(|\nabla u|^{p-2}\nabla u\right) = f(u) & \text{in } B_R, \\[4pt]
u = 0 & \text{on } \partial B_R .
\end{cases}
\end{equation}
Assume that either
\begin{itemize}
\item[(a)] \( p \ge N \), or
\item[(b)] \( p < N \) and there exists a nonincreasing function \( \phi \ge 0 \) such that
\begin{equation}\label{1-3}
  \phi \le f \le \frac{Np}{N-p}\,\phi .
\end{equation}
\end{itemize}
Then \( u>0 \) in \( B_R \). Moreover, \( u \) is radially symmetric and radially nonincreasing. Moreover,
\[
\frac{\partial u}{\partial r} < 0
\quad \text{in } \left\{ x \in B_R : 0 < u(x) < \max_{\overline{B_R}} u \right\},
\]
and this set is either an annulus or a punctured ball centered at the origin. Here \( \frac{\partial u}{\partial r} \) denotes the derivative of \( u \) in the radial direction.
\end{thmmm}
We note that the case \( p = N\) of Theorem B was also established by Kesavan--Pacella \cite{KesavanMR1382205}. We wish to highlight the additional growth assumption \eqref{1-3}. As observed in \cite{SerraMR3003296} (see Remark 2 therein), this somewhat inelegant assumption is primarily of a technical nature. Its presence prevents the result from resolving the problem in its full generality and, in particular, leaves the aforementioned conjecture of Lions open.

The principal aim of the present paper is to eliminate this restrictive assumption and to systematically reveal the inherent symmetry properties that manifest in a broader and more general class of related problems, thereby providing a deeper understanding of their underlying structural features. More precisely, we consider the following general quasilinear problem:
\begin{equation}\label{1-4}
  \begin{cases}
-\operatorname{div}\!\left(A(|\nabla u|)\nabla u\right)  = f(u) & \text{in } B_R, \\
u = 0 & \text{on } \partial B_R,
\end{cases}
\end{equation}
where $A = A(s)$ and $f = f(u)$ satisfy the following assumptions:
\begin{itemize}
  \item[(A1)] $A \in C((0,\infty))$;
  \item[(A2)] the function $s \mapsto sA(s)$ is strictly increasing on $(0,\infty)$ and satisfies $sA(s)\to 0$ as $s\to 0$;
  \item[(F1)] $f : [0,\infty)\to\mathbb{R}$ is Borel measurable.
\end{itemize}
Throughout the paper, we adopt the convention
\[
\mathbf{a}(\xi)=
\begin{cases}
A(|\xi|)\xi, & \xi\neq0,\\
0, & \xi=0.
\end{cases}
\]
The expression $A(|\xi|)\xi$ is always understood as $\mathbf{a}(\xi)$. Under \textup{(A1)} and \textup{(A2)}, the vector field $\mathbf{a}$ is continuous at the origin.

The operator
\begin{equation}\label{1-4-1}
  \operatorname{div}\!\left(A(|\nabla u|)\nabla u\right)
\end{equation}
is commonly referred to as the \emph{$A$-Laplace operator}. Notable examples include the $p$-Laplace operator, corresponding to the choice $A(s)=s^{p-2}$ for $p>1$, and the mean curvature operator, which arises when $A(s)=1/\sqrt{1+s^2}$. Another example is given by $A(s)=s^{p-2}+s^{q-2}$ with $1<p<q$, which appears in models from quantum physics; see \cite{Ben1998MR1626832}. For further background on \eqref{1-4}, we refer the reader to \cite{FraMR2232009, PucciMR2356201} and the references therein.

We say that \( u \in C^1(B_R) \cap C(\overline{B_R}) \) is a weak solution of \eqref{1-4} if \( u=0 \) on \( \partial B_R \), \( f(u)\in L^1_{\mathrm{loc}}(B_R) \), and
\begin{equation*}
  \int_{B_R} A(|\nabla u|)\nabla u\cdot\nabla\varphi\,\d x = \int_{B_R} f(u)\varphi\,\d x, \quad \text{for all }\varphi\in C_0^\infty(B_R).
\end{equation*}
Weak solutions of the corresponding Dirichlet problem in an annulus are defined analogously.

Our first main result is the following.
\begin{theorem}\label{th1}
Let \( N \ge 1 \) and \( R > 0 \). Suppose that \textup{(A1)}, \textup{(A2)}, and \textup{(F1)} hold, and assume that \( f : [0,\infty) \to \mathbb{R} \) is nonnegative.
Let \( 0\not \equiv u \in C^{1}(\overline{B_R}) \) be a nonnegative weak solution of \eqref{1-4} such that \( f(u) \in L^{1}(B_R) \).
Then \( u>0 \) in \( B_R \). Moreover, \( u \) is radially symmetric and radially nonincreasing. In addition,
\[
\frac{\partial u}{\partial r} < 0
\quad \text{in } \left\{ x \in B_R : 0 < u(x) < \max_{\overline{B_R}} u \right\},
\]
and this set is either an annulus or a punctured ball centered at the origin.
\end{theorem}

A simple corollary is as follows.
\begin{corollary}
Let \( N \ge 1 \) and \( R > 0 \). Suppose that \textup{(A1)}, \textup{(A2)}, and \textup{(F1)} hold, and assume that \( f : [0,\infty) \to \mathbb{R} \) is nonnegative and locally bounded.
Let \( 0\not \equiv u \in C^{1}(\overline{B_R}) \) be a nonnegative weak solution of \eqref{1-4}.
Then \( u>0 \) in \( B_R \). Moreover, \( u \) is radially symmetric and radially nonincreasing. In addition,
\[
\frac{\partial u}{\partial r} < 0 \quad \text{in } \left\{ x \in B_R : 0 < u(x) < \max_{\overline{B_R}} u \right\},
\]
and this set is either an annulus or a punctured ball centered at the origin.
\end{corollary}
Let us now spend a few comments on the above results. In the special case of the $p$-Laplace operator, that is, when $A(s)=s^{p-2}$ with $p>1$, the preceding corollary extends earlier results of Lions \cite{LionsMR653200}, Kesavan--Pacella \cite{KesavanMR1382205}, and Serra \cite{SerraMR3003296}. In particular, it provides an affirmative answer to the aforementioned conjecture posed by Lions in \cite{LionsMR653200}. We note that the assumption \( u\in C^1(\overline{B_R}) \) in the preceding corollary is automatically satisfied for a broad class of quasilinear elliptic operators, including the $p$-Laplace operator. Indeed, under suitable structural conditions on $A$, the local boundedness of $f$ ensures that every bounded weak solution of \eqref{1-4} belongs to \( C^{1,\alpha}(\overline{B_R}) \) for some $\alpha\in(0,1)$; see, e.g., \cite{LiebermanMR969499, PorrettaMR2557136, VeronMR3676369}.

It should be emphasized that the techniques employed in the above results are different. The proof in Gidas-Ni-Nirenberg \cite{GidasMR544879} is based on the \emph{method of moving planes}, which was introduced by Alexandrov \cite{AlexandrovMR102114, AlexandrovMR143162} and subsequently developed and applied to symmetry problems by Serrin \cite{Ser1971MR333220}. The method of moving planes has since become a central tool in the symmetry analysis of partial differential equations;
for surveys, see, for example, \cite{Bre2000MR1713872, KawohlMR1713887, Ni2004MR2103689, Pace2008MR2569326, PolacikMR2532926}. The approach of Lions \cite{LionsMR653200}, as further developed by Kesavan-Pacella \cite{KesavanMR1382205} and Serra \cite{SerraMR3003296}, combines the \emph{isoperimetric inequality} with the Pohozaev identity.

 Our approach differs from both of the aforementioned methods. Instead, we employ the technique of \emph{continuous Steiner symmetrization}; see Brock \cite{Bro1995MR1330619,Broc2000MR1758811}. The strategy can be outlined as follows. First, using continuous Steiner symmetrization, we show that the solution $u$ under consideration possesses a weaker symmetry property, referred to as \emph{local symmetry}, which is strictly weaker than global symmetry. Roughly speaking, this means that $u$ is radially symmetric and radially decreasing in certain annuli—possibly infinitely many—and is flat elsewhere. Next, by combining the strong maximum principle for the quasilinear elliptic operator with the structural assumptions imposed on the nonlinearity $f$, we upgrade this local symmetry and conclude that $u$ is in fact globally symmetric; see also \cite{BrockMR1628044,Bro2022MR4375744} for related ideas. Further details of the argument are provided in Section \ref{s3}.

We emphasize that our method applies equally well to annular domains; for a related result in the Laplace case, see \cite{ReichelMR1416582}. More precisely, we establish the following theorem.

\begin{theorem}\label{th2}
Let \( N \ge 1 \), \( R_2 > R_1 > 0 \), and \( \eta > 0 \). Assume \textup{(A1)}, \textup{(A2)}, and \textup{(F1)}, and suppose that \( f : [0,\infty) \to \mathbb{R} \) is nonnegative.
Let \( u \in C^{1}(\overline{B_{R_2}} \backslash B_{R_1}) \) be a nonnegative weak solution of
\begin{equation}\label{1-5}
\begin{cases}
-\operatorname{div}\!\big(A(|\nabla u|)\nabla u\big) = f(u) & \text{in } B_{R_2}\backslash \overline{B_{R_1}}, \\
u = \eta & \text{on } \partial B_{R_1}, \\
u = 0 & \text{on } \partial B_{R_2},
\end{cases}
\end{equation}
and assume that \( f(u) \in L^{1}(B_{R_2}\backslash \overline{B_{R_1}}) \).
Suppose further that \( u \) attains a local maximum on \( \partial B_{R_1} \); namely, there exists an open set \( V \supset \partial B_{R_1} \) such that
\begin{equation}\label{add-1}
  u \le \eta \quad \text{in } V \cap \big(B_{R_2}\backslash \overline{B_{R_1}}\big).
\end{equation}
Then \( u > 0 \) in \( B_{R_2}\backslash \overline{B_{R_1}} \). Moreover, \( u \) is radially symmetric and radially nonincreasing. In addition,
\[
\frac{\partial u}{\partial r} < 0
\quad \text{in } \left\{ x \in B_{R_2}\backslash \overline{B_{R_1}} : 0 < u(x) < \max_{\overline{B_{R_2}}\backslash B_{R_1}} u \right\},
\]
which is an annulus centered at the origin.
\end{theorem}

Similarly, we obtain the following immediate corollary.
\begin{corollary}
  Let \( N \ge 1 \), \( R_2 > R_1 > 0 \), and \( \eta > 0 \). Suppose that \textup{(A1)}, \textup{(A2)}, and \textup{(F1)} hold, and assume that \( f : [0,\infty) \to \mathbb{R} \) is nonnegative and locally bounded. Let \( u \in C^{1}(\overline{B_{R_2}} \backslash B_{R_1}) \) be a nonnegative weak solution of \eqref{1-5}. Suppose further that \( u \) attains a local maximum on \( \partial B_{R_1} \). Then \( u > 0 \) in \( B_{R_2}\backslash \overline{B_{R_1}} \). Moreover, \( u \) is radially symmetric and radially nonincreasing. In addition,
\[
\frac{\partial u}{\partial r} < 0
\quad \text{in } \left\{ x \in B_{R_2}\backslash \overline{B_{R_1}} : 0 < u(x) < \max_{\overline{B_{R_2}}\backslash B_{R_1}} u \right\},
\]
which is an annulus centered at the origin.
\end{corollary}

Note that \( u \) attains a local maximum on \( \partial B_{R_1} \) under either of the following conditions:
\begin{itemize}
\item[(a)] \( 0 \le u \le \eta \) in \( B_{R_2}\backslash\overline{B_{R_1}} \); or
\item[(b)] \( \dfrac{\partial u}{\partial \nu} > 0 \) on \( \partial B_{R_1} \), where \( \nu \) denotes the outward unit normal to \( \partial \left(B_{R_2}\backslash \overline{B_{R_1}}\right) \).
\end{itemize}
This additional assumption appears to be natural in the study of related problems; see, e.g., \cite{Hamel2023MR4556785, ReichelMR1416582}.

As a complement, we also establish a generalization of Theorem A. More precisely, we prove the following result.
\begin{theorem}\label{th3-0}
Let $N\ge 2$, $R>0$ and $p\in(1, 2]$. Suppose that \( f:[0,\infty)\to \mathbb{R} \) admits a decomposition
\begin{equation*}
  f = f_1 + f_2,
\end{equation*}
$f_1$ is locally H\"older continuous with exponent $p-1$ and $f_2$ is nondecreasing. Let $0\not\equiv u \in C^{1}(\overline{B_R})$ be a nonnegative weak solution of
\begin{equation*}
  \begin{cases}
-\Delta_p u= -\operatorname{div}\!\left(|\nabla u|^{p-2}\nabla u\right)  = f(u) & \text{in } B_R, \\
    u = 0 & \text{on } \partial B_R.
  \end{cases}
\end{equation*}
Then \( u \) is radially symmetric and strictly decreasing. More precisely, there exists a function \( U \in C^1([0,R]) \) such that
\[
u(x) = U(|x|) \quad \text{for all } x \in B_R,
\]
and
\[
U'(r) < 0 \quad \text{for all } r \in (0,R).
\]
\end{theorem}
We remark that the above theorem relaxes the hypotheses of Theorem A to include nonnegative weak solutions, thereby providing a strengthening of \cite[Theorem 3.6]{FraenkelMR1751289}. It is worth noting that Brock--Tak\'{a}\v{c} \cite{Bro2022MR4375744} obtained a closely related result; see in particular \cite[Remark 3.9 (3)]{Bro2022MR4375744}. Their conclusion, however, relies on the continuity of the nonlinearity $f$, whereas our result remains valid even when $f$ admits jump discontinuities. We also refer to \cite{DamascelliMR1648566, DamascelliMR1677254, DamascelliMR1776351} for monotonicity and symmetry results, obtained via the moving plane method, for $p$-Laplace equations with $p \in (1,2)$; see also the survey \cite[Chapter 5]{Pace2008MR2569326} and the references cited therein.

Finally, we would like to mention that quantitative counterparts of some of the above results have recently attracted considerable attention. We refer the interested reader to \cite{CiraoloMR4779387, CiraoloMR4906317, DipierroMR4927591, RossetMR1300801} and the references therein.

\smallskip
The rest of the paper is organized as follows: In Section \ref{s2}, we give some preliminary results which will be used in the sequel. The proof of Theorem \ref{th1} is given in Section \ref{s3}. Section \ref{s4} is devoted to the proof of Theorem \ref{th2}. Finally, in Section \ref{s5}, we use the methods developed in this paper to prove Theorem \ref{th3-0}.

\smallskip
\textbf{Notation}: Throughout the paper, we use the following notations. Let \( \mathcal{L}^N \) denote the \( N \)-dimensional Lebesgue measure. Let $B_R(x)$ and $Q_R(x)$ denote the open and closed balls in $\mathbb{R}^N$ with center $x$ and radius $R\ge0$, respectively. For convenience, we write $B_R:=B_R(0)$ and $Q_R:=Q_R(0)$. Given a point $y\in \R^N$ and a nonempty set $A\subset \R^N$, we define
\[
\operatorname{dist}(y,A) := \inf \{\, |y-z| : z \in A\,\}.
\]
For a function $u:\R^N\to \R$, let $\{u>a\}$ and $\{b\ge u>a\}$ denote the sets $\left\{x\in \R^N: u(x)>a \right\}$ and $\left\{x\in \R^N: b\ge u(x)>a \right\}$, respectively, ($a, b\in \R$, $a<b$). Let \( \mathcal{S}(\mathbb{R}^{N}) \) denote the class of real-valued, measurable
functions \( u \) such that
\[
  \mathcal{L}^{N}(\{ u > c \}) < +\infty,
  \qquad \text{for every } c > \inf u.
\]
Note that $\inf u=-\infty$ is allowed. We further set
\[
  \mathcal{S}_{+}(\mathbb{R}^{N})
  = \bigl\{ u \in \mathcal{S}(\mathbb{R}^{N}) : u \ge 0 \bigr\}.
\]

\section{Preliminary results}\label{s2}
In this section, we establish several preliminary results that will be used in the proofs of the main theorems.
\subsection{The strong maximum principle}
We begin by recalling the strong maximum principle for the $A$-Laplace operator associated with \eqref{1-4-1}; see \cite{PucciMR2356201}. Assume that \textup{(A1)} and \textup{(A2)} hold. Let $\varphi \in C([0,\infty))$ satisfy $\varphi(t)\ge 0$ for all $t\ge 0$ and $\varphi(0)=0$. Suppose that $u \in C^1(\Omega)$ is a distributional solution of
\begin{equation}\label{2-1}
  \mathscr{L}u \equiv \operatorname{div}\!\big(A(|\nabla u|)\nabla u\big) \le \varphi(u),
  \qquad u \ge 0 \quad \text{in } \Omega,
\end{equation}
where $\Omega \subset \mathbb{R}^N$ is a domain.

With the notation $\Psi(s)=sA(s)$ for $s>0$ and $\Psi(0)=0$, we introduce the functions
\begin{equation}\label{2-1-1}
  \mathscr{G}(s)=\int_{0}^{s}\Psi(t)\,\d t,\qquad
  H(s)=s\Psi(s)-\mathscr{G}(s),\qquad s\ge 0.
\end{equation}
Clearly, $\mathscr{G}\colon[0,\infty)\to[0,\infty)$ is strictly convex with $\mathscr{G}(0)=0$, while $H$ is continuous and strictly increasing, with $H(0)=0$. We also set $\Phi(s)=\int_{0}^{s}\varphi(t)\,\d t$.

\begin{definition}\label{def2-1}
A function $\varphi:[0,\infty)\to[0,\infty)$ is said to belong to the class $\mathscr{A}$ (that is, $\varphi\in\mathscr{A}$) if the following conditions are satisfied:
\begin{itemize}
\item[(i)] $\varphi \in C([0,\infty))$ and $\varphi(0)=0$;
\item[(ii)] $\varphi$ is nondecreasing on $(0,\delta)$ for some $\delta>0$;
\item[(iii)] either $\varphi(t)=0$ for all $t\in[0,d]$ for some $d>0$, or $\varphi(t)>0$ for all $t\in(0,\delta)$ and
\begin{equation}\label{2-2}
\int_{0^+}\frac{\d t}{H^{-1}(\Phi(t))}=\infty.
\end{equation}
\end{itemize}
\end{definition}

In the special case of the $p$-Laplace operator, one has $H(s)=\frac{p-1}{p}s^{p}$, and condition \eqref{2-2} becomes
\begin{equation}\label{2-3}
  \int_{0^+}^{}\frac{\d t}{[\Phi(t)]^{1/p}}=\infty.
\end{equation}
In particular, \eqref{2-3} is satisfied if
\begin{equation*}
  \varphi(t)\le C t^{p-1},\qquad t\in(0,\delta),
\end{equation*}
for some constant $C>0$.

By the Strong Maximum Principle (SMP) for \eqref{2-1}, we mean that if $u$ is a solution of \eqref{2-1} and vanishes at some point $x_0 \in \Omega$, then $u \equiv 0$ in $\Omega$.

The following two results can be found in \cite{PucciMR2356201}.
\begin{proposition}[Strong Maximum Principle]\label{pro1}
If $\varphi\in\mathscr{A}$, then the strong maximum principle holds for \eqref{2-1}.
\end{proposition}

\begin{proposition}[Boundary Point Lemma]\label{pro2}
Let $\varphi\in\mathscr{A}$ and let $u\in C^1(\overline{\Omega})$ be a solution of \eqref{2-1} with $u>0$ in $\Omega$. Suppose that $z \in \partial\Omega$ is a boundary point at which the interior sphere condition is satisfied, namely, there exists a ball $B \subset \Omega$ such that
\[
z \in \partial\Omega \cap \partial B.
\]
Denote by $\nu=\nu(z)$ the outward unit normal to $\partial\Omega$ at $z$. If $u(z)=0$, then one has
\[
\frac{\partial u}{\partial \nu}(z) < 0.
\]
\end{proposition}

\subsection{The continuous Steiner symmetrization}
In this subsection we recall the definition and basic properties of the \emph{continuous Steiner symmetrization}, introduced by Brock \cite{Bro1995MR1330619,Broc2000MR1758811}.

\begin{definition}[cf.\ Theorem 2.1 in \cite{Broc2000MR1758811}]
Let $M \subset \R$ be a measurable set with finite measure. For $t \ge 0$, the continuous Steiner symmetrization of $M$, denoted by $M^t$, is defined as follows.
\begin{enumerate}
\item If $M$ is an open interval $I=(a,b)$ with $a<b$, we set
\[
I^t = (a^t,b^t),
\]
where
\[
a^t = \tfrac12\bigl(a-b + e^{-t}(a+b)\bigr),
\qquad
b^t = \tfrac12\bigl(b-a + e^{-t}(a+b)\bigr).
\]

\item If $M = \bigcup_{k=1}^m I_k$, where $I_k=(a_k,b_k)$ are pairwise disjoint bounded open intervals, we define
\[
M^t = \bigcup_{k=1}^m I_k^t
\]
for $0 \le t < t_1$, where $t_1$ is the first time at which two intervals $I_{k_1}^t$ and $I_{k_2}^t$ acquire a common endpoint. At that time the touching intervals are merged into a single open interval, and the procedure is continued.

\item If $M = \bigcup_{k=1}^{\infty} I_k$, where $I_k=(a_k,b_k)$ are pairwise disjoint bounded open intervals, let
\[
M_j = \bigcup_{k=1}^j I_k, \qquad j\in\mathbb{N},
\]
and define
\[
M^t = \bigcup_{j=1}^{\infty} M_j^t.
\]

\item Finally, let $M \subset \R$ be an arbitrary measurable set with $\LL^1(M)<\infty$.  By the outer regularity of the Lebesgue measure, there exists a decreasing sequence of open sets $(A_k)_{k\in\mathbb{N}}$ of finite measure such that
\[
  M\subseteq A_k \quad \text{for all } k\in\mathbb{N},
  \qquad
  \lim_{k\to\infty}\LL^1(A_k\setminus M)=0.
\]
We then define, up to a set of measure zero,
\[
  M^t = \bigcap_{k=1}^{\infty} A_k^t.
\]
By the monotonicity and equimeasurability of the symmetrization, this definition is independent of the choice of the approximating sequence, up to a set of measure zero.
\end{enumerate}
\end{definition}

\begin{remark}
For any measurable set $M \subset \R$ with finite measure, its continuous Steiner symmetrization $M^t$ satisfies the following properties for all $0 \le t \le +\infty$; see \cite[Theorem 8]{Bro1995MR1330619}. Unless otherwise specified, equalities and inclusions between measurable sets are understood up to sets of measure zero. For open and compact sets, we always take the corresponding open and compact representatives, respectively.
\begin{enumerate}
    \item $\LL^1(M^t) = \LL^1(M)$ (Equimeasurability);
    \item If $M \subseteq E$ for some measurable set $E \subset \R$ of finite measure, then $M^t \subseteq E^t$ (Monotonicity);
    \item $(M^t)^s = M^{t+s}$ for all $0 \le s \le +\infty$ (Semigroup property);
    \item If $M$ is open (respectively, compact), then $M^t$ is open (respectively, compact) (Open/compact set property);
    \item $M^0 = M$ and $M^\infty = M^*$, where $M^*$ denotes the Steiner symmetrization of $M$, given by
    \[
    M^* =
    \begin{cases}
    \displaystyle \left[-\frac{1}{2}\LL^1(M),\frac{1}{2}\LL^1(M)\right],
    & \text{if } M \text{ is compact and nonempty}, \\[8pt]
    \displaystyle \left(-\frac{1}{2}\LL^1(M),\frac{1}{2}\LL^1(M)\right),
    & \text{otherwise}.
    \end{cases}
    \]
\end{enumerate}
\end{remark}

We now extend the definition to measurable sets $M \subseteq \R^N$ with respect to a given direction $x_1$.

\begin{definition}
Let $M \subseteq \R^N$ be measurable with $\LL^N(M) < +\infty$. Its continuous Steiner symmetrization in the $x_1$-direction is defined by
\[
M^t = \left\{ x = (x_1,x') \in \R^N : x_1 \in [M(x')]^t, \, x' \in \R^{N-1} \right\},
\]
where
\[
M(x') = \{ x_1 \in \R : (x_1,x') \in M \}.
\]
\end{definition}
\begin{remark}
  Analogous definitions apply for any direction.
\end{remark}

\begin{definition}\label{def2-3}
Let $u \in \mathcal{S}(\R^N)$. The continuous Steiner symmetrization (CStS) $u^t$ for $t \ge 0$ (in the $x_1$-direction) is defined by
\[
u^t(x) =
\begin{cases}
\sup \{ c : x \in \{ u > c \}^t \}, & x \in \bigcup_{c > \inf u} \{ u > c \}^t, \\
\inf u, & x \notin \bigcup_{c > \inf u} \{ u > c \}^t.
\end{cases}
\]
\end{definition}

\begin{proposition}[\cite{Bro1995MR1330619,Broc2000MR1758811}]\label{pro0}
   Let $u,v\in  \mathcal{S}_{+}(\mathbb{R}^{N}),\, t\in [0,+\infty]$. Then
\begin{itemize}
    \item [(1)]$\left\{u^t>c \right\}=\left\{u>c \right\}^t$ for all $c>\inf u$;
    \item [(2)]$u^0=u$ and $u^\infty=u^*$, where $u^*$ is the Steiner symmetrization of $u$ with respect to $x_1$;
    \item [(3)]If $u\le v$, then $u^t\le v^t$;
     \item [(4)]If $F$ is continuous and $F(u)\in L^1(\R^N)$ then
        \begin{equation*}
          \int_{\R^N} F(u)\,\d x= \int_{\R^N} F(u^t)\,\d x.
        \end{equation*}
        \item [(5)]If $u$ is Lipschitz continuous with Lipschitz constant $L$, then $u^t$ is Lipschitz continuous, too, with Lipschitz constant less than or equal to $L$.
        \item [(6)] If $\operatorname{supp}\,(u)\subset B_R$ for some $R>0$, then we also have $\operatorname{supp}\,(u^t)\subset B_R$. If, in addition, $u$ is Lipschitz continuous with Lipschitz constant $L$, then we have
            \begin{equation*}
              |u^t(x)-u(x)|\le LR\, t,\ \ \ \text{for all}\  x\in B_R.
            \end{equation*}
           Furthermore, there holds
           \begin{equation}\label{2-10}
             \int_{B_R}G(|\nabla u^t|)\,\d x \le  \int_{B_R}G(|\nabla u|)\,\d x,
           \end{equation}
           for every convex function $G: [0, +\infty) \to [0, +\infty)$ with $G(0)=0$.
           \item[(7)]If $\phi: \R \to [0, \infty)$ is nondecreasing and $\phi(u)\in \s$, then
    \begin{equation*}
      \phi(u^t)=[\phi(u)]^t.
    \end{equation*}
    \item[(8)]If $t_n\to t $ as $n\to +\infty$ and $u\in L^p(\R^N)$ for some $p\in [1, +\infty)$, then
    \begin{equation*}
      \lim_{n\to +\infty}\|u^{t_n}-u^t\|_p=0.
    \end{equation*}
  \end{itemize}
\end{proposition}

\subsection{Local symmetry}
In this subsection we introduce a local notion of symmetry related to continuous Steiner symmetrization; see \cite[Section 6]{Broc2000MR1758811}. The formulation given here is adapted to our purposes, although the original result holds in a more general setting.

\begin{definition}[Local symmetry]\label{def2-4}
Let $u:\R^N\to[0,\infty)$ be a continuous function with compact support, and assume that $u$ is continuously differentiable on the open set
\[
\left\{\,x\in\R^N : 0<u(x)<\sup_{\R^N}u\,\right\}.
\]
We say that $u$ is locally symmetric in the $x_1$-direction if the following property holds. Whenever $y=(y_1,y')\in\R^N$ satisfies
\[
0<u(y)<\sup_{\R^N}u,
\qquad
\partial_1 u(y)>0,
\]
and $\tilde y$ is the unique point of the form $\tilde y=(\tilde y_1,y')$ with $\tilde y_1>y_1$ such that
\[
u(y)=u(\tilde y)<u(s,y') \quad \text{for all } s\in(y_1,\tilde y_1),
\]
then
\[
\partial_i u(y)=\partial_i u(\tilde y), \quad i=2,\dots,N,
\qquad
\partial_1 u(y)=-\partial_1 u(\tilde y).
\]
\end{definition}

We say that $u$ is \emph{locally symmetric} if, after any rotation of coordinates $x\mapsto y=(y_1,y')$, the function $u$ is locally symmetric in the $y_1$-direction. Equivalently, $u$ is locally symmetric in every direction.

\begin{proposition}[cf.\  Theorem 6.1 in \cite{Broc2000MR1758811}]\label{pro3}
Let $u:\R^N\to[0,\infty)$ be locally symmetric, and set
\[
V:=\left\{x\in\R^N: 0<u(x)<\sup_{\R^N}u\right\}.
\]
Then:
\begin{itemize}
\item[(1)]$\displaystyle V=\bigcup_{k\in \Lambda} A_k \;\cup\; \{x\in V:\nabla u(x)=0\}$, where
\begin{equation*}
  A_k = B_{R_k}(z_k)\backslash Q_{r_k}(z_k),
\qquad z_k\in\R^N, \quad 0\le r_k<R_k;
\end{equation*}
\item[(2)] $\Lambda$ is countable;
\item[(3)] the sets $A_k$ are pairwise disjoint;
\item[(4)] $u(x)=h_k(|x-z_k|)$ for $x\in A_k$, where $h_k\in C([r_k,R_k])\cap C^1((r_k,R_k))$;
\item[(5)] $h_k'(r)<0$ for $r\in(r_k,R_k)$;
\item[(6)] $u(x)\ge h_k(r_k)$ for all $x\in Q_{r_k}(z_k)$ and all $k\in \Lambda$.
\end{itemize}
\end{proposition}

Roughly speaking, a locally symmetric function is radially symmetric and strictly radially decreasing on each of (possibly infinitely many) disjoint annuli, and is flat elsewhere.

\begin{remark}\label{rem0}
Note that \( \nabla u(x) = 0 \) for every \( x \in \partial A_k \), \( k \in \Lambda \),
at which \( u \) is continuously differentiable.
\end{remark}

The following symmetry criterion is due to Brock \cite{Broc2000MR1758811}.
\begin{proposition}[cf.\ Theorem 6.2 in \cite{Broc2000MR1758811}]\label{pro4}
Let $u:\R^N\to[0,\infty)$ be a Lipschitz continuous function with compact support, and let $u^t$ denote the continuous Steiner symmetrization of $u$ in the $x_1$-direction (see Definition \ref{def2-3}). Assume that $u$ is continuously differentiable on the open set
\[
V=\left\{x\in\R^N : 0<u(x)<\sup_{\R^N}u\right\}.
\]
Let $G:[0,\infty)\to[0,\infty)$ be strictly convex with $G(0)=0$. If
\[
\lim_{t\to 0}\frac{1}{t}\left(\int_{\R^N} G\bigl(|\nabla u^t|\bigr)\,\d x-\int_{\R^N} G\left(|\nabla u|\right)\,\d x\right)=0,
\]
then $u$ is locally symmetric in the $x_1$-direction.
\end{proposition}
Using this criterion, Brock established the following symmetry results for solutions to problems \eqref{1-4} and \eqref{1-5}.
\begin{proposition}[cf.\ Theorem 7.2 in \cite{Broc2000MR1758811}]\label{pro5}
Let $N\ge1$ and $R>0$. Assume \textup{(A1)}--\textup{(A2)}, and suppose that $f:[0,\infty)\to\R$ admits a decomposition $f=f_1+f_2+f_3$, where $f_1$ is continuous, $f_2$ is nondecreasing and $f_3$ is nonincreasing. Let $u\in C^1(\overline{B_R})$ be a nonnegative weak solution of \eqref{1-4}. Then \( u \) is locally symmetric, upon extending it by zero outside \( B_R \) and viewing it as a function defined on \( \mathbb{R}^{N} \).
\end{proposition}

\begin{proposition}[cf.\ Corollary 7.3 in \cite{Broc2000MR1758811}]\label{pro6}
Let \( N \ge 1 \), \( 0 < R_1 < R_2 \), and \( \eta > 0 \). Assume \textup{(A1)}--\textup{(A2)}, and suppose that \( f : [0,\infty) \to \mathbb{R} \) admits a decomposition $f=f_1+f_2+f_3$, where $f_1$ is continuous, $f_2$ is nondecreasing and $f_3$ is nonincreasing. Let $u \in C^{1}\left(\overline{B_{R_2}}\backslash B_{R_1}\right)$
be a nonnegative weak solution of \eqref{1-5}. Assume further that
\[
0 \le u \le \eta \quad \text{in } B_{R_2} \backslash \overline{B_{R_1}}.
\]
Then \( u \) is locally symmetric, after redefining it by setting
\( u \equiv \eta \) in \( B_{R_{1}} \) and \( u \equiv 0 \) in
\( \mathbb{R}^{N} \backslash B_{R_{2}} \).
\end{proposition}

\subsection{Measure-theoretic results}
In this subsection, we recall two useful results from abstract measure theory. The first is the measure-theoretic version of the change-of-variables formula.
\begin{proposition}[cf.\ Theorem C in {\cite[Chapter VIII]{HalmosMR33869}}]\label{pro7}
  Let \( T \) be a measurable transformation from a measure space \( (X, \mathcal{S}, \mu) \) into a measurable space \( (Y, \mathcal{T}) \), and let \( g \) be an extended real-valued measurable function on \( Y \). Then
\[
\int_Y g \, \d(\mu \circ T^{-1}) \;=\; \int_X (g \circ T)\, \d\mu,
\]
in the sense that if either integral exists, then so does the other and the two are equal.
\end{proposition}

The second concerns approximation by \emph{really simple functions}; see \cite[Section 1.17]{Lie2001MR1817225}.
\begin{proposition}[cf.\ Theorem 1.18 in {\cite[Section 1.17]{Lie2001MR1817225}}]\label{pro8}
Let \( (Y, \mathcal{T}, \tau) \) be a measure space such that \( \mathcal{T} \) is generated by an algebra \( \mathcal{A} \).
Assume that \( Y \) is \( \sigma \)-finite in the sense that it can be covered by countably many sets in \( \mathcal{A} \) of finite measure. Let \( f \) be a complex-valued integrable function and let \( \varepsilon > 0 \). Then there exists a really simple function \( h_\varepsilon \) such that
\begin{equation*}
\int_{Y} |f - h_\varepsilon| \, \mathrm{d}\tau < \varepsilon.
\end{equation*}
\end{proposition}

\section{Proof of Theorem \ref{th1}}\label{s3}
In this section, we present the proof of Theorem \ref{th1}. For convenience, in what follows we shall extend \( u \) by zero outside its domain and treat it as a function defined on \( \mathbb{R}^N \).

The proof proceeds in two main steps. We first prove that \( u \) is locally symmetric, and then show that the local symmetry in fact implies global symmetry.

The following result generalizes Proposition \ref{pro5}. We emphasize that the nonlinearity \( f \) is assumed to be merely Borel measurable.

\begin{lemma}\label{le3-1}
Let \( N \ge 1 \) and \( R > 0 \). Suppose that \textup{(A1)}, \textup{(A2)}, and \textup{(F1)} hold. Let \( 0\not \equiv u \in C^{1}(\overline{B_R}) \) be a nonnegative weak solution of \eqref{1-4} such that \( f(u) \in L^{1}(B_R) \). Then $u$ is locally symmetric.
\end{lemma}

\begin{proof}
We prove that \( u \) is locally symmetric in the \( x_1 \)-direction; the argument for other directions is analogous. Recalling Definition \ref{def2-3}, let \( u^t \) denote the continuous Steiner symmetrization of \( u \) in the \( x_1 \)-direction. The idea is to apply Proposition \ref{pro4} with \( G = \mathscr{G} \) (see \eqref{2-1-1} for the definition of \( \mathscr{G} \)). To this end, it suffices to show that
\[
  \int_{B_R}\mathscr{G}(|\nabla u^t|)\,\mathrm{d}x
  - \int_{B_R}\mathscr{G}(|\nabla u|)\,\mathrm{d}x
  = o(t)
\]
as \( t \to 0 \), where \( o(t) \) denotes a quantity satisfying \( \lim_{t\to 0} \frac{o(t)}{t} = 0 \). In view of \eqref{2-10}, we first observe that
\[
\int_{B_R}\mathscr{G}(|\nabla u^t|)\,\mathrm{d}x
- \int_{B_R}\mathscr{G}(|\nabla u|)\,\mathrm{d}x
\le 0.
\]
It therefore remains to prove that
\begin{equation}\label{3-2}
  \int_{B_R}\mathscr{G}(|\nabla u^t|)\,\mathrm{d}x
  - \int_{B_R}\mathscr{G}(|\nabla u|)\,\d x
  \ge o(t)
\end{equation}
as \( t \to 0 \). We take \( u^t - u \) as a test function in \eqref{1-4}; a standard approximation argument shows that \( u^t - u \) is admissible. It follows that
\begin{equation}\label{3-3}
    \int_{B_R} A(|\nabla u|) \nabla u \cdot \nabla (u^t - u) \, \mathrm{d}x
    = \int_{B_R} f(u) (u^t - u) \, \mathrm{d}x.
\end{equation}
On the other hand, by the convexity of \( \mathscr{G} \), we have
\begin{equation}\label{3-4}
\begin{split}
    \int_{B_R} \mathscr{G}(|\nabla u^t|) \, \mathrm{d}x - \int_{B_R} \mathscr{G}(|\nabla u|) \, \mathrm{d}x
    & \ge \int_{B_R} A(|\nabla u|) |\nabla u| \cdot \big(|\nabla u^t| - |\nabla u|\big) \, \mathrm{d}x \\
    & \ge \int_{B_R} A(|\nabla u|) \nabla u \cdot \nabla (u^t - u) \, \mathrm{d}x.
\end{split}
\end{equation}
Combining \eqref{3-3} and \eqref{3-4}, we obtain
\begin{equation}\label{3-5}
  \int_{B_R} \mathscr{G}(|\nabla u^t|) \, \mathrm{d}x - \int_{B_R} \mathscr{G}(|\nabla u|) \, \mathrm{d}x
  \ge \int_{B_R} f(u) (u^t - u) \, \mathrm{d}x.
\end{equation}
In view of \eqref{3-2} and \eqref{3-5}, the problem is thus reduced to showing that
\begin{equation}\label{3-6}
  \int_{B_R} f(u) (u^t - u) \, \mathrm{d}x \ge o(t)
\end{equation}
as \( t \to 0 \). To this end, it suffices to prove that for any $\varepsilon>0$, the following inequality holds:
\begin{equation}\label{3-7}
  \int_{B_R} f(u) (u^t - u) \, \mathrm{d}x \ge -\varepsilon t
\end{equation}
for all sufficiently small $t$. Recall that $u$ is Lipschitz continuous in $\R^N$. Denote its Lipschitz constant by $L$. In view of Proposition \ref{pro0} (6), we have
\begin{equation}\label{3-8}
  |u^t(x)-u(x)|\le LR\,t,\ \ \ \text{for all}\ x\in \R^N \ \text{and}\  t\ge 0.
\end{equation}
Observe that \( u \) may be regarded as a measurable mapping from \( B_R \) into \( \mathbb{R} \). Recall that the Borel $\sigma$-algebra on \( \mathbb{R} \) is generated by the algebra \( \mathcal{A} \) consisting of all finite unions of half-open
intervals (including the empty set); see \cite[Section 1.17]{Lie2001MR1817225}. By Proposition \ref{pro7} and subsequently Proposition \ref{pro8}, there exists a bounded function \( g : [0,\infty) \to \mathbb{R} \) admitting a decomposition \( g = g_1 + g_2 \), where \( g_1 \) is nondecreasing and \( g_2 \) is nonincreasing, such that
\begin{equation}\label{3-9}
  \int_{B_R}|f(u)-g(u)|\,\d x<\frac{\varepsilon}{4RL}.
\end{equation}
Moreover, we may assume that $g_1(0)=0$. Combining \eqref{3-8} and \eqref{3-9}, we conclude that
\begin{equation}\label{3-10}
  \int_{B_R} f(u) (u^t - u) \, \mathrm{d}x\ge  -\frac{\varepsilon}{2}t+\int_{B_R} g(u) (u^t - u) \, \mathrm{d}x
\end{equation}
for all $t\ge 0$. Thus, in order to establish \eqref{3-7}, it remains to verify that
\begin{equation}\label{3-11}
  \int_{B_R} g(u) (u^t - u) \, \mathrm{d}x\ge -\frac{\varepsilon}{2}t
\end{equation}
for all sufficiently small $t$. We argue as in the proof of Theorem 5.2 in \cite{Broc2000MR1758811}. We calculate that
\begin{equation}\label{3-12}
\begin{split}
     \int_{B_R} g(u) (u^t - u) \, \d x & =\int_{B_R} g_1(u) (u^t - u) \, \d x+\int_{B_R} g_2(u) (u^t - u) \, \d x \\
     & =:I_1(t)+I_2(t).
\end{split}
\end{equation}
Set $G_i(s)=\int_{0}^{s}g_i(t)\,\d t,\ i=1, 2$. By Proposition \ref{pro0} (4), we have, for \( i = 1,2 \), that
\begin{equation*}
\begin{split}
   0 &   =\int_{B_R} G_i(u^t)\,\d x-\int_{B_R} G_i(u)\,\d x \\
     & =\int_{B_R}\left( \int_{0}^{1}g_i\left(u(x)+\theta (u^t(x)-u(x)) \right) \d \theta   \right)   \left(u^t(x)- u(x)\right) \d x.
\end{split}
\end{equation*}
Let us first consider $I_1(t)$.  We have
\begin{equation}\label{3-13}
\begin{split}
 & I_1(t)   =\int_{{B_R}}g_1(u)\left(u^t- u\right)\d x \\
     &=\int_{{B_R}}g_1(u)\left(u^t- u\right)\d x- \int_{B_R}\left( \int_{0}^{1}g_1\left(u(x)+\theta (u^t(x)-u(x)) \right) \d \theta   \right)   \left(u^t(x)- u(x)\right) \d x \\
     &= \int_{{B_R}} \left[g_1(u(x))-\int_{0}^{1} g_1\left(u(x)+\theta (u^t(x)-u(x))  \right) \d \theta  \right] \left(u^t(x)- u(x)\right) \d x\\
     & \ge - \int_{{B_R}} \left|g_1(u^t(x))- g_1(u(x))\right|\left|u^t(x)- u(x)\right| \d x\\
     & \ge -\|g_1(u^t)-g_1(u)\|_{L^1({B_R})} \cdot LR\, t \\
     &\ge o(t)
\end{split}
\end{equation}
as \( t \to 0 \). Here we have used the monotonicity of \( g_{1} \), together with the fact that
\[
  \| g_{1}(u^{t}) - g_{1}(u) \|_{L^{1}(B_{R})} \to 0
  \quad \text{as } t \to 0,
\]
which follows from Proposition~\ref{pro0} (7) and (8). Similarly, for \( I_{2}(t) \), we have
\begin{equation}\label{3-14}
\begin{split}
 & I_{2}(t)  =\int_{{B_R}}g_2(u)\left(u^t- u\right)\d x \\
     &=\int_{{B_R}}g_2(u)\left(u^t- u\right)\d x- \int_{B_R}\left( \int_{0}^{1}g_2\left(u(x)+\theta (u^t(x)-u(x)) \right) \d \theta   \right)   \left(u^t(x)- u(x)\right) \d x \\
     &= \int_{{B_R}} \left[g_2(u(x))-\int_{0}^{1} g_2\left(u(x)+\theta (u^t(x)-u(x))  \right) \d \theta  \right] \left(u^t(x)- u(x)\right) \d x\\
     & \ge 0,
\end{split}
\end{equation}
where we have used the fact that $g_2$ is nonincreasing. Combining \eqref{3-12}, \eqref{3-13}, and \eqref{3-14}, we conclude that
\[
  \int_{B_R} g(u)\,(u^{t} - u)\, \mathrm{d}x \ge o(t)
  \quad \text{as } t \to 0,
\]
which yields \eqref{3-11}. The proof is thus complete.
\end{proof}

\begin{remark}
Under the hypotheses of Lemma \ref{le3-1}, the function \(u\) is locally symmetric. Consequently, for every \(t\geq 0\), the superlevel set \(\{u>t\}\) is a countable union of pairwise disjoint balls, and \(|\nabla u|\) is constant on the boundary of each such ball. In particular, \(|\nabla u|\) is constant on \(\partial B_R\).
\end{remark}

Next, we show that any nonnegative, locally symmetric function satisfying a suitable divergence-structure inequality must in fact be globally symmetric.
\begin{lemma}\label{le3-2}
Let \( 0\not \equiv u \in C^{1}(\overline{B_R}) \) be a nonnegative, locally symmetric function. Assume \textup{(A1)} and \textup{(A2)}, and suppose that
\begin{equation*}
    \mathscr{L}u \equiv \operatorname{div}\!\big(A(|\nabla u|)\nabla u\big) \le 0, \quad \text{in } B_R.
\end{equation*}
Then \( u > 0 \) in \( B_R \). Moreover, \( u \) is radially symmetric and radially nonincreasing. In addition,
\[
\frac{\partial u}{\partial r} < 0
\quad \text{in } \left\{ x \in B_R : 0 < u(x) < \max_{\overline{B_R}} u \right\},
\]
and this set is either an annulus or a punctured ball centered at the origin.
\end{lemma}
\begin{proof}
In view of Proposition \ref{pro3}, let $ A_k = B_{R_k}(z_k)\backslash Q_{r_k}(z_k)\subset B_R$ be one of the annuli arising in the decomposition described therein. We claim that $B_{R_k}(z_k)=B_R$. Indeed, suppose otherwise. Then there exists \( y \in \partial B_{R_k}(z_k) \cap B_R \). By Remark \ref{rem0}, we have \( \nabla u(y) = 0 \), whereas Proposition \ref{pro2} asserts that \( \nabla u(y) \neq 0 \). This contradiction establishes the claim. Since the sets \( A_k \), \( k \in \Lambda \), are pairwise disjoint, there can be at most one such annulus. The desired conclusion then follows, completing the proof.
\end{proof}

We are now ready to prove Theorem \ref{th1}.

\smallskip
\noindent \emph{Proof of Theorem \ref{th1}}: The result follows directly from Lemmas \ref{le3-1} and \ref{le3-2}.

\section{Proof of Theorem \ref{th2}}\label{s4}
In this section, we present the proof of Theorem \ref{th2}. The argument follows a strategy similar to that of Theorem \ref{th1}, comprising two main steps: first, the establishment of local symmetry, and second, its extension to global symmetry. Certain technical modifications of some details are, however, necessary in the course of the implementation.

For convenience, in what follows we shall redefine \( u \) by setting
\( u \equiv \eta \) in \( B_{R_1} \) and \( u \equiv 0 \) in
\( \mathbb{R}^{N} \backslash B_{R_2} \), and regard it as a function on \( \mathbb{R}^{N} \).

The following result is a generalization of Proposition \ref{pro6}. Note that the nonlinearity \( f \) is assumed to be merely Borel measurable.
\begin{lemma}\label{le4-1}
  Let \( N \ge 1 \), \( R_2 > R_1 > 0 \), and \( \eta > 0 \). Suppose that \textup{(A1)}, \textup{(A2)}, and \textup{(F1)} hold. Let \( u \in C^{1}(\overline{B_{R_2}} \backslash B_{R_1}) \) be a nonnegative weak solution of \eqref{1-5} such that \( f(u) \in L^{1}(B_{R_2}\backslash \overline{B_{R_1}}) \). Suppose further that \( u \) attains a local maximum on \( \partial B_{R_1} \) in the sense of \eqref{add-1}. Then $\min\{u, \eta\}$ and $(u-\eta)_+$ are both locally symmetric.
\end{lemma}

\begin{proof}
 Since \( u \) attains a local maximum on \( \partial B_{R_1} \), it follows from Definition \ref{def2-3} that \( u^{t} \equiv \eta \) on \( \overline{B_{R_1}} \) for all sufficiently small \( t \). It suffices to note this; the remainder of the proof then proceeds exactly as in Lemma \ref{le3-1}, together with the simple monotonicity properties (see, e.g., \cite[Lemma 4.1]{Cao2025}), and is therefore omitted.
\end{proof}

\begin{remark}
  In view of Definition \ref{def2-4}, the function $u$ is required to be differentiable on the set $\{0<u<\sup u\}$.
However, $u$ may fail to be differentiable on $\partial B_{R_1}$, and thus does not necessarily satisfy this condition.
For this reason, we formulate the conclusion in terms of $\min\{u, \eta\}$ and $(u-\eta)_+$, both of which are locally symmetric.
One could alternatively relax the assumptions in Definition \ref{def2-4}; nevertheless, the present formulation is sufficient for our purposes.
\end{remark}

Next, we show that, under a suitable divergence-structure inequality, local symmetry extends to global symmetry.
\begin{lemma}\label{le4-2}
Let \( u \in C^{1}(\overline{B_{R_2}} \backslash B_{R_1}) \) be a nonnegative function satisfying \( u = \eta \) on \( \partial B_{R_1} \) and \( u = 0 \) on \( \partial B_{R_2} \). Assume that $\min\{u,\eta\}$ is locally symmetric and that \( u \) attains a local maximum on \( \partial B_{R_1} \) in the sense of \eqref{add-1}. Suppose further that \textup{(A1)} and \textup{(A2)} hold, and that
\begin{equation*}
    \mathscr{L}u \equiv \operatorname{div}\!\big(A(|\nabla u|)\nabla u\big) \le 0, \quad \text{in } B_{R_2}\backslash \overline{B_{R_1}}.
\end{equation*}
Then \( u > 0 \) in \( B_{R_2}\backslash \overline{B_{R_1}} \). Moreover, \( u \) is radially symmetric and radially nonincreasing. In addition,
\[
\frac{\partial u}{\partial r} < 0
\quad \text{in } \left\{ x \in B_{R_2}\backslash \overline{B_{R_1}} : 0 < u(x) < \max_{\overline{B_{R_2}}\backslash B_{R_1}} u \right\},
\]
which is an annular region centered at the origin.
\end{lemma}

The proof is analogous to that of Lemma \ref{le3-2}. We first show that the decomposition associated with $\min\{u,\eta\}$ contains at most one annulus. It follows that there exists $R_0 \in [R_1, R_2)$ such that $u$ is strictly radially symmetric in $B_{R_2}\backslash \overline{B_{R_0}}$ and satisfies $u \ge \eta$ in $B_{R_0}$. If $R_0>R_1$, Proposition \ref{pro1}, applied to $u-\eta$ in $B_{R_0}\backslash\overline{B_{R_1}}$, implies that $u\equiv\eta$ in $B_{R_0}$. The desired conclusion follows, and the details are omitted.

\smallskip

We are now ready to prove Theorem \ref{th2}.

\smallskip
\noindent \emph{Proof of Theorem \ref{th2}}: The result follows directly from Lemmas \ref{le4-1} and \ref{le4-2}.

\section{Proof of Theorem \ref{th3-0}}\label{s5}

In this section, we establish a generalization of Theorem A. More precisely, we prove the following.

\begin{theorem}\label{th3}
Let $N\ge 2$, $R>0$ and $p\in(1, 2]$. Suppose that \( f:[0,\infty)\to \mathbb{R} \) admits a decomposition
\begin{equation}\label{5-0}
  f = f_1 + f_2,
\end{equation}
$f_1$ is locally H\"older continuous with exponent $p-1$ and $f_2$ is nondecreasing. Let $0\not\equiv u \in C^{1}(\overline{B_R})$ be a nonnegative weak solution of
\begin{equation}\label{5-2}
  \begin{cases}
-\Delta_p u= -\operatorname{div}\!\left(|\nabla u|^{p-2}\nabla u\right)  = f(u) & \text{in } B_R, \\
    u = 0 & \text{on } \partial B_R.
  \end{cases}
\end{equation}
Then \( u \) is radially symmetric and strictly decreasing. More precisely, there exists a function \( U \in C^1([0,R]) \) such that
\[
u(x) = U(|x|) \quad \text{for all } x \in B_R,
\]
and
\[
U'(r) < 0 \quad \text{for all } r \in (0,R).
\]
\end{theorem}

\begin{proof}
 We extend $u$ by zero outside $B_R$ and regard it as a function defined on $\mathbb{R}^N$. By Lemma \ref{le3-1}, $u$ is locally symmetric. In view of Proposition \ref{pro3}, let $A_k = B_{R_k}(z_k)\setminus Q_{r_k}(z_k) \subset B_R$ be one of the annuli arising in the decomposition described therein.

We first claim that $B_{R_k}(z_k) = B_R$. Indeed, suppose otherwise.
Then there exists $y \in \partial B_{R_k}(z_k) \cap B_R$.
By Remark \ref{rem0}, we have $\nabla u(y) = 0$. Our aim is to apply Proposition \ref{pro2}, which asserts that $\nabla u(y) \neq 0$, thereby leading to a contradiction. For clarity, we divide the argument into several cases. Observing the special structure of the decomposition in Proposition \ref{pro3}, we identify the following five possibilities:
\begin{itemize}
  \item [(1)]$\nabla u(x)=0$ in $B_\varepsilon(y)\backslash \overline{A_k}$ for some $\varepsilon>0$;
  \item [(2)]There exists another annulus $A_{k'}=B_{R_{k'}}(z_{k'})\backslash Q_{r_{k'}}(z_{k'}) \subset B_R$ in the decomposition, with $y \in \partial B_{R_{k'}}(z_{k'}) \cap B_R$ and $\nabla u(x)=0$ in $B_\varepsilon(y)\backslash \overline{A_k\cup A_{k'}}$ for some $\varepsilon>0$;
 \item [(3)]There exists another annulus $A_{k'}=B_{R_{k'}}(z_{k'})\backslash Q_{r_{k'}}(z_{k'}) \subset B_R$ in the decomposition, with $y \in \partial B_{r_{k'}}(z_{k'}) \cap B_R$;
  \item [(4)]There exists a subsequence $\{A_i=B_{R_i}(z_i)\backslash Q_{r_i}(z_i)\}$ of annuli in the decomposition, such that $z_i\to y$ and $R_i\to 0$ as $i\to \infty$;
  \item[(5)]There exists a subsequence $\{A_i=B_{R_i}(z_i)\backslash Q_{r_i}(z_i)\}$ of annuli in the decomposition, such that $\text{dist}(y, A_i)\to 0$ and $R_i-r_i\to 0$ as $i\to \infty$.
\end{itemize}
Although case (4) is covered by case (5), we list it separately for the sake of clarity. Set $\beta=u(y)$. Clearly, in both cases (1) and (2), we have $u \equiv \beta$ on some open subset of $B_\varepsilon(y)$, which implies $f(\beta) = 0$ in view of the equation $-\Delta_p u = f(u)$. Furthermore, by \eqref{5-0}, we have
\begin{equation*}
\begin{split}
   -\Delta_p (u-\beta) & =f_1(u)+f_2(u)\ge f_1(u)+f_2(\beta) \\
     & =[f_1(u)-f_1(\beta)]+[f_2(\beta)-f_2(\beta)]  \ge -C(u-\beta)^{p-1}\ \  \ \text{in}\ A_k,
\end{split}
\end{equation*}
for some constant $C>0$. Hence, we can invoke Proposition \ref{pro2} to deduce that $\nabla u(y) \neq 0$, thereby leading to a contradiction.

Next, we consider case (3). In this case, there exists a sequence $(y_i) \subset A_{k'}$ converging to $y$ such that $f(u(y_i)) > 0$ for every $i$. Indeed, if such a sequence did not exist, there would be $\varepsilon > 0$ such that $f(u(x)) \le 0$ for all $x \in A_{k'} \cap B_\varepsilon(y)$. Consequently, in $A_{k'} \cap B_\varepsilon(y)$, we have
\begin{equation*}
   \Delta_p (\beta-u) \le 0, \qquad \beta-u > 0.
\end{equation*}
Applying Proposition \ref{pro2} then yields $\nabla u(y) = -\nabla(\beta-u)(y) \neq 0$, which is a contradiction. It follows that $f_1(\beta)+f_2(\beta^+)\ge 0$. Hence, we have
\begin{equation*}
\begin{split}
   -\Delta_p (u-\beta) & =f_1(u)+f_2(u)\ge f_1(u)+f_2(\beta^+) \\
     & \ge [f_1(u)-f_1(\beta)]+[f_2(\beta^+)-f_2(\beta^+)]  \ge -C(u-\beta)^{p-1}\ \  \ \text{in}\ A_k,
\end{split}
\end{equation*}
for some constant $C>0$. Consequently, we may again invoke Proposition \ref{pro2} to deduce that $\nabla u(y) \neq 0$, thereby arriving at a contradiction.

It remains to consider cases (4) and (5), which can be treated in the same spirit as case (3). Observe that, in both cases (4) and (5), for each $i$ we can find a point $y_i \in A_i$ such that $f(u(y_i)) > 0$. Indeed, suppose by contradiction that this is not the case. Then there exists $i_0$ such that
$f(u) \le 0$ in $A_{i_0}$, and hence
\[
  -\Delta_p u \le 0 \quad \text{in } A_{i_0}.
\]
Set $M=u\big{|}_{\partial Q_{r_{i_0}}(z_{i_0})}$. It is immediate that
\begin{equation*}
   \Delta_p (M-u) \le 0,\ \ \ M-u> 0, \ \ \ \text{in}\ A_{i_0}.
\end{equation*}
Proposition \ref{pro2} then implies $\nabla u\not=0$ on $\partial Q_{r_{i_0}}(z_{i_0})$, a contradiction. Hence, there exists a sequence $(y_i)$ such that $f(u(y_i)) > 0$. Moreover, by the radiality of $u$ in $A_i$, the points $y_i$ may be chosen so that $y_i\in A_i$ and $y_i\to y$ as $i\to\infty$. It follows that $f_1(\beta)+f_2(\beta^+)\ge 0$. The remainder of the argument is unchanged, and the claim follows.

Since the sets \( A_k \), \( k \in \Lambda \), are pairwise disjoint, there can be at most one such annulus. It remains to show that this annulus, say
$A = B_{R}\backslash Q_{\rho}$, is in fact a punctured ball; that is, $\rho= 0$. Suppose by contradiction that $\rho>0$. Then $u\equiv \max_{B_R}u=:\gamma$ in $B_{\rho}$. Clearly, $f(\gamma)=0$. Hence, we have
\begin{equation*}
\begin{split}
   \Delta_p (\gamma-u) & =f_1(u)+f_2(u) \\
     & =[f_1(u)-f_1(\gamma)]+[f_2(u)-f_2(\gamma)]  \le C(\gamma-u)^{p-1}\ \  \ \text{in}\ A,
\end{split}
\end{equation*}
for some constant $C>0$. But this is impossible in view of Proposition \ref{pro2}. This completes the proof of the theorem.
\end{proof}

\begin{remark}
  The above argument extends to the more general problem \eqref{1-4} under a revised assumption on $f_1$.
  Let $f_1$ be continuous and satisfy the following local condition: for any $\tau \ge 0$, there exist $\delta>0$ and $\varphi \in \mathscr{A}$ such that
  \[
  f_1(t)-f_1(\tau)\ge -\varphi(t-\tau) \quad \text{for all}\  t\in(\tau,\tau+\delta).
  \]
  Then every nonnegative weak solution $0\not\equiv u \in C^{1}(\overline{B_R})$ is radially symmetric and radially nonincreasing. Moreover, if one restricts attention to positive weak solutions $u>0$, the above condition is only required to hold for all $\tau>0$.

  If, in addition, for any $\tau>0$ there exist $\delta>0$ and $\psi \in \mathscr{A}$ such that
  \[
  f_1(t)-f_1(\tau)\le \psi(\tau-t)   \quad \text{for all}\  t\in(\tau-\delta,\tau),
  \]
  then $u$ is strictly radially decreasing.
\end{remark}

\bigskip

\noindent \textbf{Acknowledgements}  The author is grateful to Prof. Serra for insightful discussions and valuable comments on this work, and to Xiaoliang Li for helpful conversations.

\subsection*{Data availability statement} This manuscript has no associated data.

\subsection*{Disclosure statement} The author reports no competing interests.

\bibliography{ref}

\end{document}